\documentclass[10pt,oneside,reqno]{amsart}

\usepackage[a4paper,hmargin=1in,vmargin=27mm]{geometry}

\usepackage[T1]{fontenc}
\usepackage[english]{babel}
\usepackage{amsmath}
\usepackage{amssymb}
\usepackage{amsthm}
\usepackage{mathtools}
\usepackage{enumitem}
\usepackage{etoolbox}
\usepackage{xcolor}
\usepackage{tikz}
\usepackage{ytableau}
\ytableausetup{boxsize=0.65em, centertableaux}
\usepackage{csquotes}

\usepackage[
backend=biber,
style=alphabetic,
citestyle=alphabetic,
giveninits=true,
doi=false,
isbn=false,
url=false,
maxnames=50,
maxalphanames=7
]{biblatex}

\DeclareNameAlias{default}{given-family}
\DeclareDelimFormat[bib]{nametitledelim}{\addcomma\space}
\DeclareDelimFormat{finalnamedelim}{\addspace\bibstring{and}\space}
\DeclareFieldFormat[article,incollection,unpublished]{title}{\mkbibemph{#1}}
\DeclareFieldFormat{journaltitle}{#1\isdot}
\DeclareFieldFormat[article]{volume}{\mkbibbold{#1}}
\DeclareFieldFormat[article]{number}{\mkbibparens{#1}}
\DeclareFieldFormat[article]{pages}{#1}
\renewbibmacro*{in:}{\ifentrytype{article}{}{\printtext{\bibstring{in}\intitlepunct}}}
\renewbibmacro*{volume+number+eid}{\printfield{volume}\setunit*{}\printfield{number}\setunit{\bibeidpunct}\printfield{eid}}
\renewbibmacro*{note+pages}{\printfield{pages}\setunit{\addperiod\space}\printfield{note}\newunit}

\usepackage[linktocpage=true]{hyperref}

\hypersetup{hidelinks}

\mathtoolsset{showonlyrefs,showmanualtags}

\allowdisplaybreaks

\newcommand{\sym}{\Lambda}

\newtheorem{theorem}{Theorem}

\newtheorem{corollary}[theorem]{Corollary}
\newtheorem{lemma}[theorem]{Lemma}

\theoremstyle{definition}

\newtheorem{remark}[theorem]{Remark}

\numberwithin{theorem}{section}
\numberwithin{equation}{section}

\title{Products of Rectangular Macdonald Polynomials}
\author{Nikita Safonkin}
\date{}

\address{Friedrich Schiller University Jena, Inselplatz 5, 07743 Jena, Germany.}

\email{safonkin.nik@gmail.com}

\begin{document}

\begin{abstract}
We present an explicit formula expanding the product of two Macdonald polynomials indexed by arbitrary rectangles in the Macdonald polynomial basis. The sum runs over the same partitions as in the product of the corresponding rectangular Schur functions, and each coefficient is a product of factors of the form \(1-q^it^j\) and their inverses. This settles a special case of Stanley's conjecture for the Macdonald Littlewood--Richardson coefficients.
As an application of our main theorem, we evaluate an integral of Macdonald polynomials, thereby proving Conjecture~3 in the paper \emph{\(BC_n\)-symmetric polynomials} (2005) by Eric~M.~Rains.
\end{abstract}

\maketitle

\section{Introduction}\label{sec:introduction}

Macdonald polynomials are a two-parameter generalization of Schur polynomials, which in turn are characters of irreducible polynomial representations of the general linear groups \(\mathrm{GL}(n,\mathbb C)\).
For each partition \(\lambda\), the Macdonald polynomial \(P_\lambda=P_\lambda(-;q,t)\) specializes to the Schur polynomial \(s_\lambda\) when \(t=q\).
It is an old open problem whether, for any three partitions \(\lambda,\mu,\nu\), the coefficient of \(P_\nu\) in the product \(P_\lambda P_\mu\) is nonzero as a rational function of \(q\) and \(t\) if and only if the coefficient of \(s_\nu\) in \(s_\lambda s_\mu\) is nonzero~\cite[\S4]{macdonald1988new}.
Setting \(t=q\) shows that if the Schur coefficient is nonzero, then so is the Macdonald coefficient.
The converse is much more difficult.
In this paper, we prove it when \(\lambda\) and \(\mu\) have rectangular Young diagrams.
We give an explicit product formula for each nonzero coefficient in the Macdonald expansion of \(P_\lambda P_\mu\).

When expanded in the Schur basis, the product of two Schur functions indexed by rectangular Young diagrams has all nonzero coefficients equal to \(1\). This fact was first observed by Kostant, according to Stembridge~\cite{stembridge2001multiplicity}.
To describe the product completely, it therefore suffices to determine which Schur functions occur in its expansion.
Stanley~\cite[Lemma~3.3]{stanley1986symmetries} obtained explicit expansions for equal rectangles and two related cases from the Littlewood--Richardson rule, and noted that the result could be generalized. For rectangles of equal width, the expansion follows from the classical characterization of spherical representations~\cite[Ch.~V, \S4]{helgason1984groups} (see also~\cite[Theorem~2.1]{dijkhuizen_stokman1999limit}). Okada~\cite[Theorem~2.4]{okada1998rectangular} proved the general case.
Our main result, Theorem~\ref{th:macdonald-rectangles-product} below, extends Okada's formula to the two-parameter family of Macdonald polynomials.

We apply our product formula to a conjecture of Rains on integrals of Macdonald polynomials~\cite[Conjecture~3]{rains2005bc}.
When \(q=t\), this conjecture has a clear representation-theoretic interpretation.
Let \(U(n)\) denote the group of \(n\times n\) unitary matrices.
The group \(U(k+l)\) and its block diagonal subgroup \(K=U(k)\times U(l)\) form a classical example of a Gelfand pair.
This means that for every irreducible representation \(V\) of \(U(k+l)\), the space \(V^K\) of \(K\)-invariant vectors has dimension at most one.
The irreducible representations \(V\) for which this space is one-dimensional are well known~\cite[Ch.~V, \S4]{helgason1984groups}.
Averaging the action of \(K\) on \(V\) by integrating it against normalized Haar measure gives the projection onto \(V^K\).
Taking the trace, one sees that the average of the character of \(V\) over \(K\) is equal to \(\dim V^K\).
Recall that if \(V\) has highest weight \(\lambda\), its character at \(g\in U(k+l)\) is the Schur polynomial \(s_\lambda\) evaluated at the eigenvalues of \(g\).
Weyl's integration formula expresses this average as an integral of \(s_\lambda\) over the torus \(\mathbb T^{k+l}\).
Thus, the integral equals \(1\) if \(V\) contains a nonzero \(K\)-invariant vector and \(0\) otherwise.
Rains~\cite[Conjecture~3]{rains2005bc} proposed a two-parameter analogue of this integral identity for Macdonald polynomials.
The connection with the product of rectangular Macdonald polynomials is that the integral in Rains's conjecture is precisely a Macdonald Littlewood--Richardson coefficient for two rectangles of equal height.
This observation allows us to deduce the conjecture from our main theorem (see Corollary~\ref{cor:rains-three}).

\subsection*{AI disclosure}
The main results of this paper (Theorem~\ref{th:macdonald-rectangles-product} and Corollary~\ref{cor:rains-three}) were obtained through long discussions with \mbox{OpenAI's} \mbox{ChatGPT} (Astra~6, 6.2, and~6.3). I also used ChatGPT to prepare the manuscript. I take full responsibility for the contents of this paper.

\section{Main results}\label{sec:main-results}

\subsection{The product formula}\label{subsec:rectangular-product}
We begin by recalling the formula for Schur functions.

\begin{figure}[htbp]
\centering
\resizebox{0.78\linewidth}{!}{\begingroup
\definecolor{rectexampleblue}{RGB}{0,120,180}
\newcommand{\rectexamplecells}[1]{%
    \foreach \length [count=\row from 0] in {#1} {
        \foreach \column in {1,...,\length} {
            \draw (\column-1,\row) rectangle (\column,\row+1);
        }
    }
}
\newcommand{\rectexampleshadeeta}{%
    \fill[rectexampleblue!35] (0,0) -- (2,0) -- (2,1) -- (1,1) -- (1,3) -- (0,3) -- cycle;
}
\begin{tikzpicture}[x=12pt,y=-12pt,line width=0.75pt,every node/.style={font=\footnotesize,inner sep=2pt}]
% First row: lambda, mu, and eta.
\begin{scope}[shift={(1,0)}]
\rectexamplecells{2,2,2,2}
\node[anchor=south] at (1,-0.5) {$\lambda=(a^b)=(2^4)$};
\end{scope}

\begin{scope}[shift={(11.5,0)}]
\rectexamplecells{3,3,3}
\node[anchor=south] at (1.5,-0.5) {$\mu=(c^d)=(3^3)$};
\end{scope}

\begin{scope}[shift={(25,0)}]
\rectexampleshadeeta
\rectexamplecells{2,1,1}
\node[anchor=south] at (1,-0.5) {$\eta=(2,1,1)$};
\end{scope}

% Second row: the cut-and-move construction.
\begin{scope}[shift={(0,6.5)}]
% Place mu to the right of lambda, with their top edges aligned.
\begin{scope}
\rectexamplecells{5,5,5,2}
\node[anchor=south] at (2.5,-0.6) {$\lambda+\mu=(5,5,5,2)$};
\end{scope}

\draw[->] (5.8,2) -- (9.2,2);

% Highlight the rotated copy of eta in the lower-right corner of mu.
\begin{scope}[shift={(10,0)}]
\fill[rectexampleblue!35] (4,0) -- (5,0) -- (5,3) -- (3,3) -- (3,2) -- (4,2) -- cycle;
\rectexamplecells{5,5,5,2}
\end{scope}

\draw[->,rectexampleblue,line width=0.9pt] (15.2,1) .. controls (19,1) and (20,4.8) .. (23.8,4.8);
\node[anchor=south,align=center] at (19.5,1) {rotate by \(180^\circ\)\\and move below};

% The resulting partition, with eta restored to its usual orientation at the bottom.
\begin{scope}[shift={(24,0)}]
\begin{scope}[shift={(0,4)}]
\rectexampleshadeeta
\end{scope}
\rectexamplecells{4,4,3,2,2,1,1}
\node[anchor=south] at (2,-0.6) {$\nu(\eta)=(4,4,3,2,2,1,1)$};
\end{scope}
\end{scope}
\end{tikzpicture}
\endgroup}
\caption{An example of \(\nu(\eta)\), with \(a=2\), \(b=4\), \(c=3\), and \(d=3\).}\label{fig:macdonald-rectangle-construction}
\end{figure}
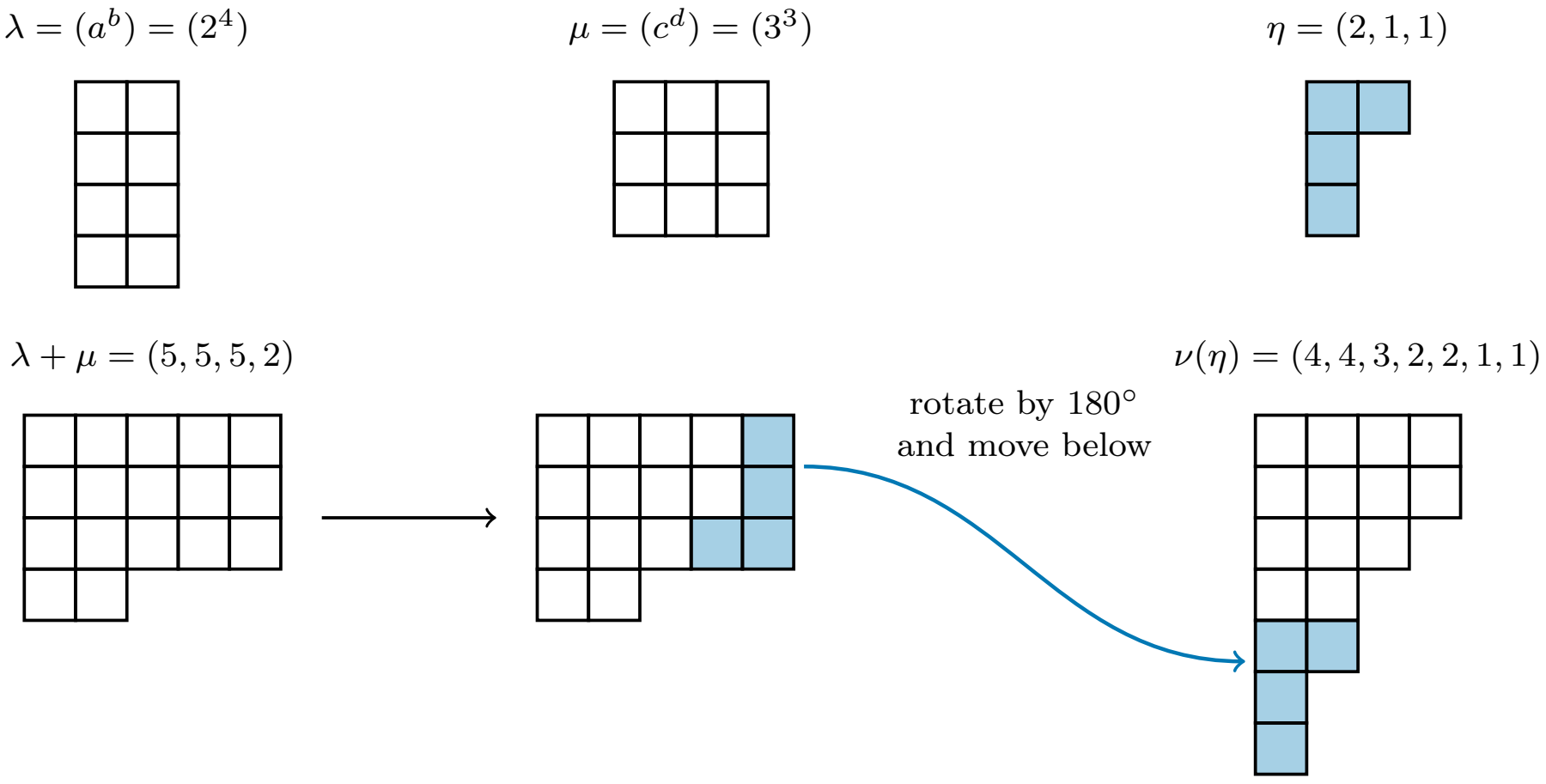

Let \(\lambda=(a^b)\) and \(\mu=(c^d)\), where \(a,b,c,d\geq1\). Interchanging \(\lambda\) and \(\mu\) if necessary, assume that \(b\geq d\), and put \(m:=\min\{a,c\}\).
For a Young diagram \(\eta\subseteq(m^d)\), place \(\mu\) immediately to the right of \(\lambda\), with their top edges aligned, obtaining the Young diagram \(\lambda+\mu=((a+c)^d,a^{b-d})\). Cut a copy of \(\eta\) rotated by \(180^\circ\) from the lower-right corner of \(\mu\) inside \(\lambda+\mu\), rotate it back, and place it below \(\lambda\). Denote the resulting Young diagram by \(\nu(\eta)\) (see Figure~\ref{fig:macdonald-rectangle-construction}).
In other words, after appending zero parts so that \(\eta=(\eta_1,\ldots,\eta_d)\), we have
\[
    \nu(\eta):=(a+c-\eta_d,\ldots,a+c-\eta_1,\underbrace{a,\ldots,a}_{b-d\text{ terms}},\eta_1,\ldots,\eta_d).
\]

\begin{theorem}[{\cites[Theorem~2.4]{okada1998rectangular}[cf.][Lemma~3.3]{stanley1986symmetries}}]\label{th:schur-rectangles-product}
Let \(\lambda=(a^b)\) and \(\mu=(c^d)\) be rectangular Young diagrams, where \(a,b,c,d\geq1\) and \(b\geq d\). With the notation above, we have
\[
    s_\lambda s_\mu=\sum_{\eta\subseteq(m^d)}s_{\nu(\eta)}.
\]
\end{theorem}

We now turn to the Macdonald case. Set
\[
    b_\lambda(s;q,t):=\frac{1-q^{a_\lambda(s)}t^{l_\lambda(s)+1}}{1-q^{a_\lambda(s)+1}t^{l_\lambda(s)}},
    \qquad b_\lambda(q,t):=\prod_{s\in\lambda}b_\lambda(s;q,t),
\]
where \(a_\lambda(s)\) and \(l_\lambda(s)\) are the arm and leg lengths of the box \(s\), respectively. Unless otherwise indicated, we omit the parameters \(q,t\) from the notation and write \(b_\lambda(s)\) and \(b_\lambda\) for \(b_\lambda(s;q,t)\) and \(b_\lambda(q,t)\), respectively.

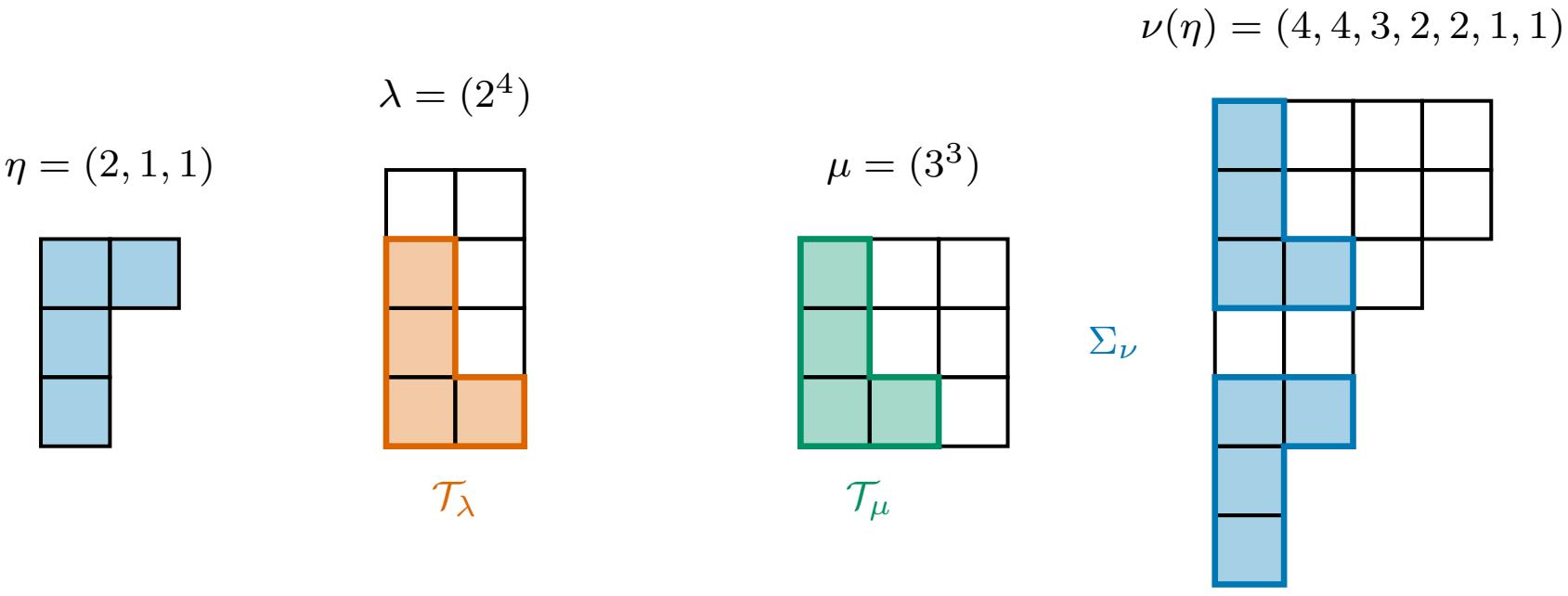
\begin{figure}[htbp]
\centering
\begingroup
\definecolor{rectanglelambda}{RGB}{220,101,0}
\definecolor{rectanglemu}{RGB}{0,145,100}
\definecolor{rectanglenu}{RGB}{0,120,180}
\newcommand{\coefficientcells}[1]{%
    \foreach \length [count=\row from 0] in {#1} {
        \foreach \column in {1,...,\length} {
            \draw (\column-1,\row) rectangle (\column,\row+1);
        }
    }
}
\newcommand{\coefficientreflectedfill}[1]{%
    \fill[#1!35] (0,0) -- (1,0) -- (1,2) -- (2,2) -- (2,3) -- (0,3) -- cycle;
}
\newcommand{\coefficientreflectedoutline}[1]{%
    \draw[#1,line width=1.25pt] (0,0) -- (1,0) -- (1,2) -- (2,2) -- (2,3) -- (0,3) -- cycle;
}
\begin{tikzpicture}[x=14pt,y=-14pt,line width=0.75pt,every node/.style={font=\footnotesize,inner sep=2pt}]
% The original eta.
\begin{scope}[shift={(0,2)}]
\fill[rectanglenu!35] (0,0) -- (2,0) -- (2,1) -- (1,1) -- (1,3) -- (0,3) -- cycle;
\coefficientcells{2,1,1}
\node[anchor=south] at (1,-0.6) {$\eta=(2,1,1)$};
\end{scope}

% Lambda: its selected cells are (2,1), (3,1), (4,1), and (4,2).
\begin{scope}[shift={(5,1)}]
\begin{scope}[shift={(0,1)}]
\coefficientreflectedfill{rectanglelambda}
\end{scope}
\coefficientcells{2,2,2,2}
\begin{scope}[shift={(0,1)}]
\coefficientreflectedoutline{rectanglelambda}
\end{scope}
\node[anchor=south] at (1,-0.6) {$\lambda=(2^4)$};
\node[anchor=north,text=rectanglelambda] at (1,4.35) {$\mathcal T_\lambda$};
\end{scope}

% Mu: its selected cells have the same positions as in the upper part of nu.
\begin{scope}[shift={(11,2)}]
\coefficientreflectedfill{rectanglemu}
\coefficientcells{3,3,3}
\coefficientreflectedoutline{rectanglemu}
\node[anchor=south] at (1.5,-0.6) {$\mu=(3^3)$};
\node[anchor=north,text=rectanglemu] at (1,3.35) {$\mathcal T_\mu$};
\end{scope}

\begin{scope}[shift={(17,0)}]
% Sigma_nu comprises the upper cells T_mu = {(1,1), (2,1), (3,1), (3,2)} and the lower eta.
\coefficientreflectedfill{rectanglenu}
% Both components of Sigma_nu have the same blue fill and outline.
\fill[rectanglenu!35] (0,4) -- (2,4) -- (2,5) -- (1,5) -- (1,7) -- (0,7) -- cycle;
\coefficientcells{4,4,3,2,2,1,1}
\coefficientreflectedoutline{rectanglenu}
\draw[rectanglenu,line width=1.25pt] (0,4) -- (2,4) -- (2,5) -- (1,5) -- (1,7) -- (0,7) -- cycle;
\node[anchor=south] at (2,-0.6) {$\nu(\eta)=(4,4,3,2,2,1,1)$};
\node[anchor=east,text=rectanglenu] at (-0.9,3.5) {$\Sigma_\nu$};
\end{scope}
\end{tikzpicture}
\endgroup
\caption{The collections of boxes \(\mathcal T_\lambda\), \(\mathcal T_\mu\), and \(\Sigma_\nu\) for the example in Figure~\ref{fig:macdonald-rectangle-construction}: \(\mathcal T_\lambda\) is orange, \(\mathcal T_\mu\) is green, and both components of \(\Sigma_\nu\) are blue.}\label{fig:macdonald-rectangle-coefficient-boxes}
\end{figure}

With the notation of Theorem~\ref{th:schur-rectangles-product}, fix \(\eta\subseteq(m^d)\) and set \(\nu:=\nu(\eta)\). Reflect \(\eta\) across a horizontal line and place a copy of the reflected diagram in the lower-left corner of each of \(\lambda\) and \(\mu\). Denote the resulting sets of boxes by \(\mathcal T_\lambda\) and \(\mathcal T_\mu\), respectively. In \(\nu\), place a third reflected copy in the lower-left corner of the first \(d\) rows. Its union with the copy of \(\eta\) appended below \(\lambda\) is denoted by \(\Sigma_\nu\) (see Figure~\ref{fig:macdonald-rectangle-coefficient-boxes}).

\begin{theorem}\label{th:macdonald-rectangles-product}
Let \(\lambda=(a^b)\) and \(\mu=(c^d)\) be rectangular Young diagrams, where \(a,b,c,d\geq1\) and \(b\geq d\). With the notation above, we have
\begin{equation}\label{eq:macdonald-rectangles-expansion}
    P_\lambda P_\mu=\sum_{\eta\subseteq(m^d)}f_{\lambda\mu}^{\nu(\eta)}(q,t)P_{\nu(\eta)},
\end{equation}
where
\begin{equation}\label{eq:macdonald-rectangles-region-coefficient}
    f_{\lambda\mu}^{\nu(\eta)}(q,t)
    =\frac{\displaystyle\prod_{s\in\Sigma_\nu}b_\nu(s)}
         {\displaystyle\prod_{s\in\mathcal T_\lambda}b_\lambda(s)
          \prod_{s\in\mathcal T_\mu}b_\mu(s)},
    \mathrlap{\qquad\qquad \nu=\nu(\eta).}
\end{equation}
In particular, \(f_{\lambda\mu}^{\nu(\varnothing)}(q,t)=1\), so the coefficient of \(P_{\lambda+\mu}\) is \(1\).
\end{theorem}

At \(q=t\), each box factor is \(1\), so Theorem~\ref{th:macdonald-rectangles-product} specializes to Theorem~\ref{th:schur-rectangles-product}.

\begin{remark}\label{rem:rectangles-explicit-coefficient}
The three reflected copies of \(\eta\) in~\eqref{eq:macdonald-rectangles-region-coefficient} can be identified with a single set of boxes. Align the lower-left corners of \(\lambda\) and \(\mu\). Their intersection is the rectangle \((m^d)\), which we also place in the upper-left corner of \(\nu\). Let \(\mathcal T\) be the reflection of \(\eta\) across the horizontal midline of \((m^d)\). The images of \(\mathcal T\) in \(\lambda\), \(\mu\) and \(\nu\) are \(\mathcal T_\lambda\), \(\mathcal T_\mu\) and the upper part of \(\Sigma_\nu\), respectively (see Figure~\ref{fig:macdonald-rectangle-coefficient-boxes}).

Write \(b_{u,v}\) for the factor \(b_\alpha(s)\) of a box \(s\in\alpha\) with arm length \(u\) and leg length \(v\). Then
\begin{equation}\label{eq:macdonald-rectangles-coefficient}
    f_{\lambda\mu}^{\nu(\eta)}(q,t)
    =b_\eta\prod_{s\in\mathcal T}\frac{b_\nu(s)}{b_{(a^d)}(s)\,b_{(c^d)}(s)}
    =b_\eta\prod_{(i,j)\in\eta}
    \frac{b_{a+c-\eta_i-j,\,b-d+\eta'_j+i-1}}{b_{a-j,\,i-1}\,b_{c-j,\,i-1}}.
\end{equation}
\end{remark}

\subsection{A conjecture of Rains}\label{subsec:rains}

We begin with the Schur case.
Fix integers \(k\ge l\ge0\) and embed \(U(k)\times U(l)\) block diagonally in \(U(k+l)\).
Recall that a dominant integral weight of \(U(k+l)\) is a tuple \(\lambda=(\lambda_1,\ldots,\lambda_{k+l})\in\mathbb Z^{k+l}\) such that \(\lambda_i\ge\lambda_{i+1}\) for \(1\le i<k+l\).
Let \(s_\lambda\) be the character of the irreducible \(U(k+l)\)-module \(V_\lambda\) of highest weight \(\lambda\).
The averaging argument in Section~\ref{sec:introduction} and the characterization of spherical representations~\cite[Ch.~V, \S4]{helgason1984groups} (see also~\cite[Theorem~2.1]{dijkhuizen_stokman1999limit}) give
\[
\begin{aligned}
 \int_{U(k)\times U(l)}s_\lambda(A\oplus B)\,dA\,dB
 &=\dim(V_\lambda)^{U(k)\times U(l)}\\
 &=\begin{cases}
  1,&\text{if }\lambda=(\rho_1,\ldots,\rho_l,0^{k-l},-\rho_l,\ldots,-\rho_1),\\
  0,&\text{otherwise},
 \end{cases}
\end{aligned}
\]
where \(dA\) and \(dB\) are Haar measures on \(U(k)\) and \(U(l)\), respectively, each normalized to have total mass one, and \(\rho\) ranges over partitions of length at most \(l\), padded with zeros if necessary.

Applying Weyl's integration formula, one obtains
\begin{equation}\label{eq:schur-torus}
\begin{aligned}
 &\frac{1}{k!\,l!}\int_{\mathbb T^{k+l}}s_\lambda(X,Y)
 \prod_{1\le i<j\le k}|x_i-x_j|^2
 \prod_{1\le i<j\le l}|y_i-y_j|^2\,dX\,dY\\
 &\qquad\qquad=\begin{cases}
  1,&\text{if }\lambda=(\rho_1,\ldots,\rho_l,0^{k-l},-\rho_l,\ldots,-\rho_1),\\
  0,&\text{otherwise},
 \end{cases}
\end{aligned}
\end{equation}
where \(X=(x_1,\ldots,x_k)\in\mathbb T^k\) and \(Y=(y_1,\ldots,y_l)\in\mathbb T^l\) are the eigenvalues of \(A\) and \(B\), respectively, and \(\mathbb T\) is the unit circle. On the torus \(\mathbb T^n\) we use the normalized Haar measure \(dZ=\prod_{i=1}^n dz_i/(2\pi\sqrt{-1}\,z_i)\), with \(Z=(z_1,\ldots,z_n)\).

In the Macdonald analogue of~\eqref{eq:schur-torus} conjectured by Rains~\cite[Conjecture~3]{rains2005bc}, the vanishing condition is unchanged and the value \(1\) is replaced by a product depending on \(\rho\), \(q\) and \(t\). Venkateswaran proved the Hall--Littlewood case \(q=0\) in~\cite[Theorem~20]{venkateswaran2012vanishing}.

For a dominant integral weight \(\lambda\) of \(U(n)\) and \(p\in\mathbb Z_{\ge0}\) such that \(\nu=\lambda+(p^n)\) is a partition, set
\[
 P_\lambda(z_1,\ldots,z_n;q,t):=(z_1\cdots z_n)^{-p}P_\nu(z_1,\ldots,z_n;q,t).
\]
Since \(P_{\nu+(1^n)}(z_1,\ldots,z_n)=(z_1\cdots z_n)P_\nu(z_1,\ldots,z_n)\), this definition is independent of \(p\).

Write \((u;q):=\prod_{j\ge0}(1-uq^j)\). Set
\[
 \Delta(X;q,t):=\prod_{i\ne j}\frac{(x_i/x_j;q)}{(tx_i/x_j;q)}.
\]

Below we consider integrals over tori \(\mathbb T^n\). Since we work with symmetric functions over \(\mathbb Q(q,t)\), we define each such integral to be the constant term of the integrand in the integration variables.

For \(n\ge0\), set
\[
 \mathcal Z_n:=\int_{\mathbb T^n}\Delta(X;q,t)\,dX
 =n!\left(\frac{(t;q)}{(q;q)}\right)^n
 \prod_{i=1}^n\frac{(qt^{i-1};q)}{(t^i;q)},
\]
where the second equality follows from Macdonald's constant term identity.

For each partition \(\rho\), set
\[
 C^-_\rho(x):=\prod_{\mathclap{(i,j)\in\rho}}\bigl(1-xq^{\rho_i-j}t^{\rho'_j-i}\bigr),\quad
 C^+_\rho(x):=\prod_{\mathclap{(i,j)\in\rho}}\bigl(1-xq^{\rho_i+j-1}t^{2-\rho'_j-i}\bigr),\quad
 C^0_\rho(x):=\prod_{\mathclap{(i,j)\in\rho}}\bigl(1-xq^{j-1}t^{1-i}\bigr).
\]
We suppress the parameters \(q,t\) and write \(C^0_\rho(x,y):=C^0_\rho(x)C^0_\rho(y)\).

\begin{corollary}[{\cite[Conjecture~3]{rains2005bc}}]\label{cor:rains-three}
Set \(\mathcal Z_{k,l}:=\mathcal Z_k\mathcal Z_l\). For any dominant integral weight \(\lambda\) of \(U(k+l)\),
\[
 \frac{1}{\mathcal Z_{k,l}}\int_{\mathbb T^{k+l}}
 P_\lambda(X,Y)\,\Delta(X;q,t)\Delta(Y;q,t)\,dX\,dY=0
\]
unless \(\lambda=(\rho_1,\ldots,\rho_l,0^{k-l},-\rho_l,\ldots,-\rho_1)\) for some partition \(\rho\) of length at most \(l\), in which case it equals
\begin{equation}\label{eq:rains-three}
 \frac{C^-_\rho(q)\,C^+_\rho(qt^{k+l-2})\,C^0_\rho(t^k,t^l)}
      {C^-_\rho(t)\,C^+_\rho(t^{k+l-1})\,C^0_\rho(qt^{k-1},qt^{l-1})}.
\end{equation}
\end{corollary}

\subsection{Connection to Stanley's conjecture}\label{subsec:stanley-conjecture}
The Macdonald Littlewood--Richardson coefficients \(f_{\lambda\mu}^{\nu}(q,t)\) are the structure constants of the algebra \(\sym\) of symmetric functions over \(\mathbb Q(q,t)\) with respect to the Macdonald polynomial basis. In other words,
\[
    P_\lambda P_\mu=\sum_\nu f_{\lambda\mu}^{\nu}(q,t)P_\nu.
\]
When \(q=t\), Macdonald polynomials specialize to Schur functions, so \(f_{\lambda\mu}^{\nu}(q,q)\) is independent of \(q\) and equals the ordinary Littlewood--Richardson coefficient \(c_{\lambda\mu}^{\nu}\).
If \(f_{\lambda\mu}^{\nu}(q,t)\) is a product of factors \((1-q^it^j)^{\pm1}\) with \(i,j\in\mathbb Z_{\geq0}\) and \(i+j>0\), its specialization at \(q=t\) is a product of factors \((1-q^{i+j})^{\pm1}\). Since this specialization is constant and equals \(c_{\lambda\mu}^{\nu}\), evaluating the product at \(q=0\) gives \(c_{\lambda\mu}^{\nu}=1\).
Loosely speaking, Stanley's conjecture for Macdonald polynomials asserts the converse: if \(c_{\lambda\mu}^{\nu}=1\), then \(f_{\lambda\mu}^{\nu}(q,t)\) is a product of the above form. More precisely, the conjecture predicts that this coefficient is a quotient of products of \(b_\rho(s)\), with the numerator indexed by a subset of boxes of \(\nu\) and the denominator by subsets of boxes of \(\lambda\) and \(\mu\), and with as many factors in the numerator as in the denominator.
Stanley~\cite[Conjecture~8.5]{stanley1989jack} originally formulated the conjecture only for Jack polynomials. His version uses the integral normalization and is equivalent to the Jack specialization of the formulation above.
The generalization to Macdonald polynomials was studied by Naqvi~\cite{naqvi2016product} and by Matveev and Wei~\cite{matveev_wei2023factorization}.
Theorem~\ref{th:macdonald-rectangles-product} proves Stanley's conjecture for Macdonald polynomials in a partial case when both \(\lambda\) and \(\mu\) are rectangles.

\section{Proofs}\label{sec:rectangular-products}
We use the notation and conventions of~\cite[Chapter~VI]{macdonald}. Let \(P_\lambda=P_\lambda(-;q,t)\) be the Macdonald polynomial indexed by \(\lambda\), and let \(\sym\) be the algebra of symmetric functions over \(\mathbb Q(q,t)\). We write \(|\lambda|\), \(\ell(\lambda)\), and \(\lambda'\) for the size, length, and conjugate of \(\lambda\). We will denote the dominance order by \(\leq_{\mathrm{dom}}\), which means that \(\mu\leq_{\mathrm{dom}}\lambda\) if and only if \(|\mu|=|\lambda|\) and \(\sum_{i=1}^k\mu_i\leq\sum_{i=1}^k\lambda_i\) for all \(k\geq 1\).

For a box \(s=(i,j)\in\lambda\), its arm and leg lengths are \(a_\lambda(s):=\lambda_i-j\) and \(l_\lambda(s):=\lambda'_j-i\).

The Macdonald polynomial \(P_\lambda\) is homogeneous of degree \(|\lambda|\) and satisfies \(P_\lambda=m_\lambda+\sum_{\mu<_{\mathrm{dom}}\lambda}u_{\lambda\mu}(q,t)m_\mu\), where \(m_\mu\) is the monomial symmetric function and the sum is over partitions of \(|\lambda|\). In \(N\) variables, \(P_\lambda\) vanishes if \(\ell(\lambda)>N\); the remaining polynomials form a basis of the symmetric polynomials in those variables.

\begin{proof}[\normalfont\bfseries Proof of Remark~\ref{rem:rectangles-explicit-coefficient}]
Deleting the first \(b-d\) rows of \(\lambda\) leaves the arm and leg lengths of every remaining box unchanged. In particular, for each \((r,j)\in\mathcal T\) we have \(b_\lambda(b-d+r,j)=b_{(a^d)}(r,j)\). The corresponding boxes in \(\mu=(c^d)\) and \(\nu\) both have coordinates \((r,j)\). The boxes of \(\Sigma_\nu\) outside \(\mathcal T\) form a copy of \(\eta\) below \(\lambda\). Their arm and leg lengths are the same as in \(\eta\), so they contribute \(b_\eta\). This gives the first equality in~\eqref{eq:macdonald-rectangles-coefficient}.

For the second equality, let \((i,j)\in\eta\). Its reflection \(s=(d+1-i,j)\) has leg length \(i-1\) in both \((a^d)\) and \((c^d)\), and arm lengths \(a-j\) and \(c-j\), respectively. In \(\nu\), the row containing \(s\) has length \(a+c-\eta_i\). Below \(s\) in column \(j\) there are \(i-1\) boxes in the first \(d\) rows, one in each of the next \(b-d\) rows and \(\eta'_j\) in the copy of \(\eta\) below \(\lambda\). Thus
\[
    a_\nu(s)=a+c-\eta_i-j,\qquad
    l_\nu(s)=b-d+\eta'_j+i-1.
\]
Substitution gives the second equality.
\end{proof}

In the proof of Theorem~\ref{th:macdonald-rectangles-product}, we will use the following lemma due to Baker and Forrester~\cite[(4.3)]{baker_forrester1999}. We reproduce their argument for completeness.

\begin{lemma}\label{lem:macdonald-rectangle-complement}
Let \(n\geq1\) and \(u\geq0\) be integers. For \(\kappa\subseteq(u^n)\), let \(\kappa^*=(u-\kappa_n,\ldots,u-\kappa_1)\) be its complement in \((u^n)\), padding \(\kappa\) with zeros if necessary. Then
\begin{equation}\label{eq:macdonald-rectangle-complement}
    (x_1\cdots x_n)^u P_\kappa(x_1^{-1},\ldots,x_n^{-1})=P_{\kappa^*}(x_1,\ldots,x_n).
\end{equation}
\end{lemma}

\begin{proof}
The transformation
\begin{equation}\label{eq:rectangle-complement-transformation}
    f(x_1,\ldots,x_n)\longmapsto (x_1\cdots x_n)^u f(x_1^{-1},\ldots,x_n^{-1})
\end{equation}
preserves the Macdonald scalar product in \(n\) variables~\cite[Chapter~VI, (9.3)]{macdonald}. Hence the polynomials \(f_\kappa(x_1,\ldots,x_n):=(x_1\cdots x_n)^u P_\kappa(x_1^{-1},\ldots,x_n^{-1})\) for \(\kappa\subseteq(u^n)\) are pairwise orthogonal. They are also orthogonal to every \(P_\lambda\) with \(\lambda\not\subseteq(u^n)\). Indeed, the transformation~\eqref{eq:rectangle-complement-transformation} preserves the space of symmetric polynomials of degree at most \(u\) in each variable. This space has the natural basis \(\{m_\rho:\rho\subseteq(u^n)\}\) of monomial symmetric polynomials. By triangularity, \(\{P_\rho:\rho\subseteq(u^n)\}\) is also a basis, as is its image \(\{f_\rho:\rho\subseteq(u^n)\}\) under the involution~\eqref{eq:rectangle-complement-transformation}. Since this involution sends \(m_\rho\) to \(m_{\rho^*}\) and taking the complement preserves the dominance order, \(f_\kappa(x_1,\ldots,x_n)\) equals \(m_{\kappa^*}\) plus a linear combination of \(m_\mu\) with \(\mu<_{\mathrm{dom}}\kappa^*\). By uniqueness of the Macdonald polynomials, \(f_\kappa(x_1,\ldots,x_n)=P_{\kappa^*}(x_1,\ldots,x_n)\).
\end{proof}

\begin{lemma}\label{lem:macdonald-column-removal}
Let \(\lambda,\mu,\nu\) be arbitrary partitions. For any partition \(\rho\), let \(\widehat\rho\) denote the partition obtained by deleting its first column, with \(\widehat\varnothing=\varnothing\). If \(\ell(\nu)>\ell(\lambda)+\ell(\mu)\), then \(f_{\lambda\mu}^{\nu}(q,t)=0\). If \(\ell(\nu)=\ell(\lambda)+\ell(\mu)\), then
\begin{equation}\label{eq:rectangles-column-removal}
    \frac{b_\lambda b_\mu}{b_\nu}f_{\lambda\mu}^{\nu}(q,t)
    =\frac{b_{\widehat\lambda} b_{\widehat\mu}}{b_{\widehat\nu}}
    f_{\widehat\lambda\,\widehat\mu}^{\widehat\nu}(q,t).
\end{equation}
\end{lemma}

\begin{proof}
We first prove the identity dual to~\eqref{eq:rectangles-column-removal}. Namely, if \(\nu_1=\lambda_1+\mu_1\), then
\begin{equation}\label{eq:rectangles-row-removal}
    f_{\lambda\mu}^{\nu}(q,t)=f_{\lambda^-\mu^-}^{\nu^-}(q,t),
\end{equation}
where \(\rho^-=(\rho_2,\rho_3,\ldots)\). By~\cite[Chapter~VI, \S4, Example~1]{macdonald}, the leading term of \(P_\rho\) in \(x_1\) is \(x_1^{\rho_1}P_{\rho^-}(x_2,x_3,\ldots)\). For fixed \(\rho_1\), these coefficients are linearly independent. Thus the expansion
\[
    P_\lambda P_\mu=\sum_\nu f_{\lambda\mu}^{\nu}(q,t)P_\nu
\]
contains no terms with \(\nu_1>\lambda_1+\mu_1\). Comparing coefficients of \(x_1^{\lambda_1+\mu_1}\) gives~\eqref{eq:rectangles-row-removal}.

By~\cite[Chapter~VI, (7.3)]{macdonald},
\begin{equation}\label{eq:macdonald-duality}
    f_{\lambda'\mu'}^{\nu'}(t,q)=\frac{b_\lambda b_\mu}{b_\nu}f_{\lambda\mu}^{\nu}(q,t).
\end{equation}
If \(\ell(\nu)>\ell(\lambda)+\ell(\mu)\), then \(\nu'_1>\lambda'_1+\mu'_1\), so \(f_{\lambda'\mu'}^{\nu'}(t,q)=0\) and hence \(f_{\lambda\mu}^{\nu}(q,t)=0\).

If \(\ell(\nu)=\ell(\lambda)+\ell(\mu)\), then \(\nu'_1=\lambda'_1+\mu'_1\). Applying~\eqref{eq:rectangles-row-removal} to \(\lambda',\mu',\nu'\) with \(q,t\) interchanged and using \((\rho')^-=(\widehat\rho)'\), we obtain
\[
    f_{\lambda'\mu'}^{\nu'}(t,q)
    =f_{(\widehat\lambda)'(\widehat\mu)'}^{(\widehat\nu)'}(t,q).
\]
Applying~\eqref{eq:macdonald-duality} to both sides gives~\eqref{eq:rectangles-column-removal}.
\end{proof}

\begin{proof}[\normalfont\bfseries Proof of Theorem~\ref{th:macdonald-rectangles-product}]
Let \(C_\eta\) denote the right-hand side of~\eqref{eq:macdonald-rectangles-region-coefficient}. We prove Theorem~\ref{th:macdonald-rectangles-product} by induction on \(d+m\). If \(d=0\) or \(m=0\), one of the rectangles is empty and the only term is indexed by \(\eta=\varnothing\), with \(C_\varnothing=1\). Suppose now that \(d,m\geq1\).

We first determine all coefficients in~\eqref{eq:macdonald-rectangles-expansion} with \(\ell(\nu)<b+d\). Set \(n=b+d-1\) and specialize the product in~\eqref{eq:macdonald-rectangles-expansion} to the variables \(x_1,\ldots,x_n\). Since \(P_\nu(x_1,\ldots,x_n)=0\) for \(\ell(\nu)>n\), we have
\[
    P_\lambda(x_1,\ldots,x_n)P_\mu(x_1,\ldots,x_n)
    =\sum_{\substack{|\nu|=ab+cd\\ \ell(\nu)\leq b+d-1}}
    f_{\lambda\mu}^{\nu}(q,t)P_\nu(x_1,\ldots,x_n).
\]

Since \(n-b=d-1\) and \(n-d=b-1\), applying Lemma~\ref{lem:macdonald-rectangle-complement} to \(\lambda\) in \((a^n)\) and to \(\mu\) in \((c^n)\) gives
\begin{equation}\label{eq:rectangles-complement-product}
    P_\lambda(x_1,\ldots,x_n)P_\mu(x_1,\ldots,x_n)
    =(x_1\cdots x_n)^{a+c}P_{(a^{d-1})}(x_1^{-1},\ldots,x_n^{-1})P_{(c^{b-1})}(x_1^{-1},\ldots,x_n^{-1}).
\end{equation}
The first rectangle \(\lambda^*=(a^{d-1})\) is now shorter than the second rectangle \(\mu^*=(c^{b-1})\). Applying the induction hypothesis to this pair, we obtain
\begin{multline}\label{eq:rectangles-complement-expansion}
    P_{(a^{d-1})}(x_1^{-1},\ldots,x_n^{-1})P_{(c^{b-1})}(x_1^{-1},\ldots,x_n^{-1})\\
    =\sum_{\eta\subseteq(m^{d-1})} C_\eta
    P_{(a+c-\eta_{d-1},\ldots,a+c-\eta_1,c^{b-d},\eta_1,\ldots,\eta_{d-1})}(x_1^{-1},\ldots,x_n^{-1}).
\end{multline}
The coefficient \(C_\eta\) is unchanged since~\eqref{eq:macdonald-rectangles-coefficient} is symmetric in \(a,c\) and depends on \(b,d\) only through \(b-d\).

We substitute the expansion~\eqref{eq:rectangles-complement-expansion} into~\eqref{eq:rectangles-complement-product}. By Lemma~\ref{lem:macdonald-rectangle-complement} with \(u=a+c\), we return to \(x_1,\ldots,x_n\) by taking complements in \(((a+c)^n)\). For each partition, we append a zero to its \(n-1\) entries, reverse their order, and subtract each entry from \(a+c\). The result is
\[
    (a+c,a+c-\eta_{d-1},\ldots,a+c-\eta_1,a^{b-d},\eta_1,\ldots,\eta_{d-1})=\nu(\eta).
\]
Thus
\[
    P_\lambda(x_1,\ldots,x_n)P_\mu(x_1,\ldots,x_n)
    =\sum_{\substack{\eta\subseteq(m^d)\\ \eta_d=0}} C_\eta P_{\nu(\eta)}(x_1,\ldots,x_n).
\]
This determines all coefficients \(f_{\lambda\mu}^{\nu}(q,t)\) with \(\ell(\nu)<b+d\).

By Lemma~\ref{lem:macdonald-column-removal}, \(f_{\lambda\mu}^{\nu}(q,t)=0\) if \(\ell(\nu)>b+d\). For \(\ell(\nu)=b+d\), the same lemma reduces the computation of \(f_{\lambda\mu}^{\nu}(q,t)\) to that of \(f_{\widehat\lambda\,\widehat\mu}^{\widehat\nu}(q,t)\), where \(\widehat\lambda=((a-1)^b)\) and \(\widehat\mu=((c-1)^d)\).
By the induction hypothesis,
\[
    P_{\widehat\lambda}P_{\widehat\mu}
    =\sum_{\rho\subseteq((m-1)^d)}
    f_{\widehat\lambda\,\widehat\mu}^{\kappa(\rho)}(q,t)P_{\kappa(\rho)},
\]
where \(\kappa(\rho)=(a+c-2-\rho_d,\ldots,a+c-2-\rho_1,(a-1)^{b-d},\rho_1,\ldots,\rho_d)\). Let \(\eta\) denote \(\rho+(1^d)\). Adding a column of height \(b+d\) to \(\kappa(\rho)\) gives \(\nu(\eta)\) as defined just before Theorem~\ref{th:schur-rectangles-product}, since \(a+c-2-\rho_i+1=a+c-\eta_i\). The map \(\rho\mapsto\rho+(1^d)\) is a bijection onto the set of partitions \(\eta\subseteq(m^d)\) with \(\eta_d>0\).

Reindexing the sum and using \(\kappa(\rho)=\widehat{\nu(\eta)}\), we obtain
\[
    P_{\widehat\lambda}P_{\widehat\mu}
    =\sum_{\substack{\eta\subseteq(m^d)\\ \eta_d>0}}
    f_{\widehat\lambda\,\widehat\mu}^{\widehat{\nu(\eta)}}(q,t)P_{\widehat{\nu(\eta)}}.
\]

Hence, by Lemma~\ref{lem:macdonald-column-removal}, the partitions of length \(b+d\) occurring in \(P_\lambda P_\mu\) are precisely the \(\nu(\eta)\) with \(\eta\subseteq(m^d)\) and \(\eta_d>0\), and their coefficients are
\begin{equation}\label{eq:rectangles-column-restoration}
    f_{\lambda\mu}^{\nu(\eta)}(q,t)
    =\frac{b_{\nu(\eta)}b_{\widehat\lambda}b_{\widehat\mu}}
          {b_\lambda b_\mu b_{\widehat{\nu(\eta)}}}
    f_{\widehat\lambda\,\widehat\mu}^{\widehat{\nu(\eta)}}(q,t).
\end{equation}

Fix such an \(\eta\) and set \(\rho=\eta-(1^d)\) and \(\nu=\nu(\eta)\). By the induction hypothesis, \(f_{\widehat\lambda\,\widehat\mu}^{\widehat\nu}(q,t)\) is given by~\eqref{eq:macdonald-rectangles-region-coefficient} with \((\lambda,\mu,\eta)\) replaced by \((\widehat\lambda,\widehat\mu,\rho)\), as \(\widehat\nu=\kappa(\rho)\). This gives all factors of \(C_\eta\) outside the first column. Indeed, deleting the first column of \(\lambda,\mu,\nu\) turns each copy of \(\eta\) into a copy of \(\rho\) and preserves the arm and leg lengths of the remaining boxes.
Similarly, for each \(\tau\in\{\lambda,\mu,\nu\}\), we have \(b_\tau(i,j)=b_{\widehat\tau}(i,j-1)\) whenever \((i,j)\in\tau\) and \(j>1\), so \(b_\tau/b_{\widehat\tau}=\prod_{i=1}^{\ell(\tau)}b_\tau(i,1)\).
Only first-column factors therefore remain in the prefactor in~\eqref{eq:rectangles-column-restoration}. Of these, \(b_\nu(d+i,1)\) cancels against \(b_\lambda(i,1)\) for \(1\leq i\leq b-d\), since both boxes have arm \(a-1\) and leg \(b-i\). Since \(\eta_d>0\), the remaining boxes are exactly the first-column boxes of \(\mathcal T_\lambda,\mathcal T_\mu\) and \(\Sigma_\nu\). Thus \(f_{\lambda\mu}^{\nu(\eta)}(q,t)=C_\eta\), completing the induction.
\end{proof}

\begin{proof}[\normalfont\bfseries Proof of Corollary~\ref{cor:rains-three}]
Choose \(p\geq1\) such that \(\nu=\lambda+(p^{k+l})\) is a partition. The coproduct formula for \(P_\nu\)~\cite[Chapter~VI, (7.9\(^{\prime}\))]{macdonald} gives
\[
 P_\nu(X,Y)
 =\sum_{\substack{\ell(\alpha)\leq k\\ \ell(\beta)\leq l}}
 \frac{b_\alpha b_\beta}{b_\nu}\,
 f_{\alpha\beta}^{\nu}(q,t)\,P_\alpha(X)P_\beta(Y).
\]
Divide both sides by \((x_1\cdots x_k)^p(y_1\cdots y_l)^p\). The left-hand side becomes \(P_\lambda(X,Y)\), while on the right we have \(P_{\alpha-(p^k)}(X)P_{\beta-(p^l)}(Y)\).

Let \(I_{k,l}(F)\) denote the normalized integral in Corollary~\ref{cor:rains-three} with \(F(X,Y)\) in place of \(P_\lambda(X,Y)\).
We now apply \(I_{k,l}\) to both sides of the resulting identity. Since the weight factors as \(\Delta(X;q,t)\Delta(Y;q,t)\), we can integrate the two Macdonald polynomials separately. Each integral is the normalized Macdonald scalar product of the corresponding polynomial with \(P_0=1\). The orthogonality of Macdonald polynomials gives
\[
 I_{k,l}\bigl(P_{\alpha-(p^k)}(X)P_{\beta-(p^l)}(Y)\bigr)
 =\begin{cases}
  1,&\text{if }\alpha-(p^k)=0\text{ and }\beta-(p^l)=0,\\
  0,&\text{otherwise}.
 \end{cases}
\]
Thus only the term with \(\alpha=(p^k)\) and \(\beta=(p^l)\) can contribute, and we obtain
\begin{equation}\label{eq:rains-projection}
    I_{k,l}(P_\lambda)
    =\frac{b_{(p^k)}b_{(p^l)}}{b_\nu}\,f_{(p^k)(p^l)}^\nu(q,t)
    =f_{(k^p)(l^p)}^{\nu'}(t,q),
\end{equation}
where the second equality follows from~\cite[Chapter~VI, (7.3)]{macdonald}.

Applying Theorem~\ref{th:macdonald-rectangles-product} to \(P_{(k^p)}P_{(l^p)}\) with \(q\) and \(t\) interchanged, we find that \(I_{k,l}(P_\lambda)\) vanishes unless
\[
    \nu'=(k+l-\gamma_p,\ldots,k+l-\gamma_1,\gamma_1,\ldots,\gamma_p)
    \qquad\text{for some }\gamma\subseteq(l^p).
\]
Put \(\rho=\gamma'\). Reading off the column lengths of \(\nu'\), we obtain
\[
    \nu=(p+\rho_1,\ldots,p+\rho_l,p^{k-l},p-\rho_l,\ldots,p-\rho_1).
\]
Subtracting \((p^{k+l})\) gives precisely the condition on \(\lambda\) in the corollary.

We now apply the second expression in~\eqref{eq:macdonald-rectangles-coefficient} to \(f_{(k^p)(l^p)}^{\nu'}(t,q)\) in~\eqref{eq:rains-projection}, with \(a=k\), \(c=l\), \(b=d=p\) and \(\eta=\rho'\). This gives
\[
 f_{(k^p)(l^p)}^{\nu'}(t,q)
 =b_{\rho'}(t,q)\prod_{(j,i)\in\rho'}
 \frac{b_{k+l-\rho'_j-i,\,\rho_i+j-1}(t,q)}
      {b_{k-i,\,j-1}(t,q)\,b_{l-i,\,j-1}(t,q)}.
\]
Since \(b_{u,v}(t,q)=1/b_{v,u}(q,t)\) and transposition interchanges arm and leg lengths, we have \(b_{\rho'}(t,q)=1/b_\rho(q,t)\). Applying these identities and replacing each \((j,i)\in\rho'\) by \((i,j)\in\rho\), we obtain
\[
 I_{k,l}(P_\lambda)
 =\frac{1}{b_\rho}\prod_{(i,j)\in\rho}
 \frac{b_{j-1,\,k-i}\,b_{j-1,\,l-i}}
      {b_{\rho_i+j-1,\,k+l-\rho'_j-i}}.
\]

By the definitions of \(C^-_\rho\) and \(C^+_\rho\),
\[
\begin{aligned}
 \frac{1}{b_\rho}
 &=\prod_{(i,j)\in\rho}
 \frac{1-q^{\rho_i-j+1}t^{\rho'_j-i}}{1-q^{\rho_i-j}t^{\rho'_j-i+1}}
 =\frac{C^-_\rho(q)}{C^-_\rho(t)},\\
 \prod_{(i,j)\in\rho}\frac{1}{b_{\rho_i+j-1,\,k+l-\rho'_j-i}}
 &=\prod_{(i,j)\in\rho}
 \frac{1-q^{\rho_i+j}t^{k+l-\rho'_j-i}}{1-q^{\rho_i+j-1}t^{k+l+1-\rho'_j-i}}
 =\frac{C^+_\rho(qt^{k+l-2})}{C^+_\rho(t^{k+l-1})}.
\end{aligned}
\]
For \(h=k\) or \(h=l\), we have
\[
 \prod_{(i,j)\in\rho}b_{j-1,\,h-i}
 =\prod_{(i,j)\in\rho}\frac{1-q^{j-1}t^{h-i+1}}{1-q^jt^{h-i}}
 =\frac{C^0_\rho(t^h)}{C^0_\rho(qt^{h-1})}.
\]
Combining these identities gives~\eqref{eq:rains-three}.
\end{proof}

\printbibliography

\end{document}